\documentclass[11pt]{article}
\usepackage[letterpaper,margin=1in]{geometry}
\usepackage[T1]{fontenc}
\usepackage{lmodern,amsmath,amssymb,amsthm,mathtools,microtype}
\usepackage{tikz}
\usepackage{enumitem}
\usepackage{caption}
\usepackage{hyperref}
\definecolor{ink}{RGB}{22,60,100}
\definecolor{teal}{RGB}{0,100,102}
\hypersetup{colorlinks=true,linkcolor=ink,citecolor=ink,urlcolor=ink,
   pdfauthor={Shira Zerbib},pdftitle={A linear bound for piercing axis-parallel rectangles}}
\newtheorem{theorem}{Theorem}
\newtheorem{lemma}[theorem]{Lemma}
\newtheorem{proposition}[theorem]{Proposition}
\newtheorem{corollary}[theorem]{Corollary}
\newcommand{\F}{\mathcal F}
\newcommand{\R}{\mathcal R}
\newcommand{\V}{\mathcal V}
\newcommand{\dep}{\operatorname{depth}}
\newcommand{\arr}[1]{\mathrel{\xrightarrow{#1}}}
\newcommand{\lab}{\ell}
\newcommand{\pr}{\mathbb P}
\newcommand{\E}{\mathbb E}
\newcommand{\eps}{\varepsilon}
\newcommand{\arxiv}[1]{\href{https://arxiv.org/abs/#1}{arXiv:#1}}

\title{\vspace{-2em}\bfseries\LARGE A linear bound for piercing axis-parallel rectangles}
\author{Shira Zerbib\thanks{Department of Mathematics, Iowa State University, Ames, IA 50011, USA.
\href{mailto:zerbib@iastate.edu}{\texttt{zerbib@iastate.edu}}.
Shira Zerbib was supported in part by NSF CAREER award \mbox{DMS-2336239}, Simons Foundation award \mbox{MP-TSM-00002629}, and the Scott Hanna Professorship at Iowa State University.}}
\date{}
\begin{document}
\maketitle
\vspace{-2em}
\begin{abstract}
We prove that every finite family of axis-parallel rectangles in the plane with no $k+1$ pairwise disjoint members can be pierced by $O(k)$ points. This answers a question of Gy\'arf\'as and Lehel and improves the bound of $O(k\log\log k\,\log\log\log k)$ due to Rao, Eom and Kim.
\end{abstract}

\section{Introduction}

Let $\F$ be a finite family of nonempty sets. A \emph{matching} in $\F$ is a subfamily of pairwise disjoint sets, and a \emph{piercing set} for $\F$ is a set of points meeting every member of $\F$. The \emph{matching number} $\nu(\F)$ is the maximum size of a matching in $\F$, and the \emph{piercing number} $\tau(\F)$ is the minimum size of a piercing set for $\F$.

How many points are needed to pierce a family $\F$ of axis-parallel rectangles in the plane with $\nu(\F)=k$? Clearly, at least $k$ points are needed. For intervals on the line, $k$ points always suffice. For rectangles, even when $k=2$, we may need $3$ points, as witnessed by $5$ rectangles whose intersection graph is a cycle~\cite{gl}.

In 1985, Gy\'arf\'as and Lehel~\cite{gl} asked whether $\tau(\F)=O(k)$. K\'arolyi~\cite{karolyi} proved that $\tau(\F)=O(k\log k)$. This bound was improved to $O(k(\log\log k)^2)$ by Correa, Feuilloley, P\'erez-Lantero and Soto~\cite{cfps} and recently to $O(k\log\log k\,\log\log\log k)$ by Rao, Eom and Kim~\cite{rek}. We answer the question of Gy\'arf\'as and Lehel in the affirmative.

\begin{theorem}\label{thm:main}
There is an absolute constant $c<1.6\cdot 10^{11}$ such that for every finite family $\F$ of axis-parallel rectangles in the plane,
\[
                         \tau(\F)\le c\,\nu(\F).
\]
\end{theorem}

In 1965, Wegner~\cite{wegner} conjectured that $\tau(\F)\le 2\nu(\F)-1$ for every nonempty such family. Ajwani, Gajjala, Raman and Ray~\cite{ajwani} recently disproved this conjecture. In fact, for every $\eps>0$ there are families $\F$ with $\tau(\F)\ge (5/2-\eps)\nu(\F)$~\cite{ajwani,bal}. Thus the best possible constant in Theorem~\ref{thm:main} is at least $5/2$.

The \emph{depth} of $\F$ is the maximum number of its members containing a common point. Our main step in the proof of Theorem~\ref{thm:main} is the following result.

\begin{theorem}\label{thm:packing}
There is an absolute constant $A$ such that if $\F$ is a finite family of axis-parallel rectangles in the plane and $\F$ has depth $D\ge 1$, then $\nu(\F)\ge |\F|/(AD)$.
\end{theorem}

This gives the following Ramsey bound for rectangles.

\begin{corollary}\label{cor:ramsey}
Let $s,t\ge 2$ be integers. Every family of more than $A(s-1)(t-1)$ axis-parallel rectangles in the plane contains $s$ pairwise disjoint members or $t$ members with a common point.
\end{corollary}

\section{Proof of Theorem~\ref{thm:packing}}\label{sec:lp}

Throughout the proof a rectangle is the product of $2$ nonempty intervals, and all families are finite. If $\F$ has depth $D$, then $|\F|\le D\tau(\F)$, since each point pierces at most $D$ members of $\F$. Thus Theorem~\ref{thm:packing} would follow from Theorem~\ref{thm:main} with $A=c$. We prove Theorem~\ref{thm:packing} first. In doing so, we obtain the bound on the fractional piercing number that we need for Theorem~\ref{thm:main}.

A \emph{fractional matching} in $\F$ assigns a weight $z_R\ge 0$ to each $R\in\F$ so that $\sum_{R\ni p}z_R\le 1$ for every point $p$. A \emph{fractional piercing} of $\F$ assigns nonnegative weights to finitely many points so that the sum of the weights in each $R\in\F$ is at least $1$. Let $\nu^*(\F)$ and $\tau^*(\F)$ be the maximum weight of a fractional matching and the minimum weight of a fractional piercing, respectively. It suffices to keep a representative point for each subfamily of the form $\{R\in\F:p\in R\}$. We obtain finite dual linear programs with rational coefficients, and thus
\[
                    \nu(\F)\le \nu^*(\F)=\tau^*(\F)\le \tau(\F).
\]
As Rao, Eom and Kim~\cite{rek} observed, the argument of Correa et al.~\cite{cfps} gives $\tau^*(\F)=O(k\log\log k)$, where $k=\nu(\F)$. We remove the factor $\log\log k$ by proving the following proposition. We say that rectangles are in \emph{general position} if all endpoints on each axis are distinct.

\begin{proposition}\label{prop:depth}
There is an absolute constant $A$ such that every family $\R$ of closed bounded rectangles in general position, of depth $D$ and with no member containing another, satisfies $|\R|\le AD\nu(\R)$.
\end{proposition}

Passing to the inclusion-minimal members of $\F$ preserves $\tau^*(\F)$, since every member contains a minimal member. To apply Proposition~\ref{prop:depth} to this smaller family, we replace the weights of an optimal fractional matching by multiplicities.

\begin{lemma}\label{lem:lp}
Proposition~\ref{prop:depth} implies that $\tau^*(\F)\le A\nu(\F)$ for every finite family $\F$ of rectangles, and hence implies Theorem~\ref{thm:packing}.
\end{lemma}

\begin{proof}
We first reduce to closed bounded rectangles. On each axis choose a point in each projection interval and in each nonempty intersection of $2$ such intervals. Replace each interval by the closed convex hull of the chosen points it contains, retaining the original indices. This preserves the intersection graph. By the Helly property for intervals applied in both coordinates, the subfamilies with a common point are precisely the cliques of this graph. In particular, the depth and $\nu(\F)$ are unchanged. The constraints on a fractional matching are precisely the inequalities $\sum_{R\in C}z_R\le 1$ for all cliques $C$, together with nonnegativity. Thus $\nu^*(\F)$ and hence $\tau^*(\F)$ are unchanged as well.

We may assume that $\F$ is nonempty. Keeping $1$ copy of each inclusion-minimal member preserves $\tau^*(\F)$ by the observation above. It also preserves $\nu(\F)$, since we may replace each rectangle of a matching by a minimal member contained in it.

Since the linear program has rational coefficients and a bounded feasible region, the reduced family has a rational optimal fractional matching. Write its weights as $z_R=m_R/q$, where $q$ is a positive integer and the $m_R$ are nonnegative integers. Replace each $R$ by $m_R$ copies. This gives $q\nu^*(\F)$ rectangles of depth at most $q$, since $q\sum_{R\ni p}z_R\le q$ for each $p$. A matching uses at most $1$ copy of each rectangle and thus has size at most $\nu(\F)$.

Enlarge each copy by the same sufficiently small positive amount on each side. Disjoint rectangles remain disjoint, and intersecting rectangles now intersect in their interiors. The strict inequalities witnessing noncontainment between distinct minimal members persist. We can therefore translate the copies by small generic vectors so that all endpoints on each axis are distinct, preserving intersections and noncontainment between copies of different originals. Copies of the same rectangle still intersect and, being distinct translates of a bounded rectangle, cannot contain each other.

The depth, which equals the clique number, is still at most $q$. By Proposition~\ref{prop:depth},
\[
                    q\tau^*(\F)=q\nu^*(\F)\le Aq\nu(\F).
\]
Dividing by $q$ proves the first assertion. Finally, if $\F$ has depth $D\ge 1$, assigning weight $1/D$ to every member of $\F$ gives $|\F|/D\le \nu^*(\F)\le A\nu(\F)$, as desired.
\end{proof}

\phantomsection\label{sec:label}Let $\R$ satisfy the hypotheses of Proposition~\ref{prop:depth} and let $n=|\R|$. We may assume that $n>0$. We will find a random subfamily of expected size $\Omega(n/D)$ in which the expected number of intersecting pairs is $O(n/D)$. A second sampling followed by the deletion of a member of each remaining intersecting pair will give the desired matching.

Write $R=X_R\times Y_R$ for $R\in\R$. We say that $H$ \emph{crosses $T$ vertically} if
\[
                       X_H\subsetneq X_T\qquad\text{and}\qquad Y_H\supsetneq Y_T.
\]
Equivalently, $T$ crosses $H$ horizontally. If $2$ rectangles intersect and neither contains a corner of the other, then they cross. Indeed, on some axis the projection of the first rectangle strictly contains that of the second, and on the other axis the reverse inclusion holds.

Suppose we select each rectangle independently with probability $1/D$. At most $4D$ rectangles contain a corner of a given rectangle, so the expected number of pairs of this type is at most $4n/D$. For crossings the same estimate fails. For example, take $m$ pairwise disjoint vertical rectangles and $m$ pairwise disjoint horizontal rectangles, with each vertical rectangle crossing every horizontal rectangle. The depth is $2$, and the expected number of selected crossing pairs is $m^2/4$.

To control the crossings, we assign each rectangle $R$ an integer label $\lab(R)$ so that $\lab(H)<\lab(T)$ whenever $H$ crosses $T$ vertically. We will use the differences between labels to restrict which rectangles can be sampled together.

Let $N$ be the least power of $2$ with $N\ge D$. For each $W=N,N/2,\ldots,1$, partition $[0,N)$ into intervals $[a,a+W)$ with $a$ a multiple of $W$. We call $W$ a \emph{scale} and the intervals \emph{cells of width $W$}. We modify the decomposition of Chalermsook and Walczak~\cite{cw} to allow comparisons between rectangles with labels in consecutive cells.

For each $R\in\R$ let
\[
         \V(R)=\{H\in\R:Y_H\supsetneq Y_R,\ X_H\cap X_R\ne\varnothing\}.
\]
If $H$ crosses $T$ vertically, then $X_H\subsetneq X_T$, and thus
\begin{equation}\label{eq:inherit}
                         \V(H)\cup\{H\}\subseteq\V(T).
\end{equation}

Process the rectangles in decreasing order of height, breaking ties arbitrarily. When we reach $R$, each $H\in\V(R)$ already has a label $\lab(H)$. For $x\in X_R$ and an integer $0\le m\le N$, let
\[
          d_R(x,m)=|\{H\in\V(R): x\in X_H,\ \lab(H)<m\}|.
\]
For every $x\in X_R$ start with the cell $[0,N)$. As long as the current cell has width greater than $1$, let $m$ be its midpoint. Choose the right half if $d_R(x,m)\ge m$ and the left half otherwise. In particular, $d_R(x,m)$ counts all labels below $m$ among the rectangles of $\V(R)$ over $x$, including those to the left of the current cell. Let $\lab_x(R)$ be the left endpoint of the resulting unit cell. Define
\[
                     \lab(R)=\max_{x\in X_R}\lab_x(R)
\]
and choose a \emph{witness} $x_R\in X_R$ for which the maximum is attained. Such a witness exists since there are only $N$ possible values of $\lab_x(R)$.

Every cell $[a,b)$ containing $\lab_x(R)$ occurred in the search at $x$. Hence
\begin{equation}\label{eq:cell}
                      d_R(x,a)\ge a,\qquad d_R(x,b)<b.
\end{equation}
Indeed, a positive lower endpoint was obtained by choosing a right half, and an upper endpoint smaller than $N$ by choosing a left half. The first inequality is automatic for $a=0$. For $b=N$, fix any $y\in Y_R$. All the rectangles counted by $d_R(x,N)$ contain $(x,y)$, as does $R$. Thus $d_R(x,N)\le D-1<N$.

For a cell $I$ and a rectangle $T$ let
\[
       E_I(T)=\{x_H:H\in\R\text{ crosses }T\text{ vertically and }\lab(H)\in I\}.
\]
These witnesses will allow us to count rectangles in $\V(T)$ even when their labels and $\lab(T)$ lie in different cells.

\begin{lemma}\label{lem:adjacent}
If $H$ crosses $T$ vertically, then $\lab(H)<\lab(T)$. Moreover, if $I=[a,a+W)$ is a cell and $\lab(T)$ lies in $I$ or its immediate successor of width $W$, then for every $x\in E_I(T)$,
\begin{equation}\label{eq:virtual}
            |\{U\in\V(T):\lab(U)\in I,\ x\in X_U\}|<2W.
\end{equation}
\end{lemma}

\begin{proof}
Suppose that $H$ crosses $T$ vertically. Compare the searches for $H$ and $T$ at the same point $x=x_H\in X_H\subset X_T$. By~\eqref{eq:inherit}, $d_T(x,m)\ge d_H(x,m)$ for every $m$. At the first step at which the searches differ, if any, $T$ chooses the right half and $H$ the left half. Thus $\lab_x(T)\ge\lab_x(H)=\lab(H)$.

Suppose that equality holds and let $h=\lab(H)$. Applying~\eqref{eq:cell} to the unit cell $[h,h+1)$ for both rectangles, and counting $H$ itself in $d_T(x,h+1)$, gives
\[
                 h+1>d_T(x,h+1)\ge d_H(x,h)+1\ge h+1,
\]
a contradiction. Hence $\lab(H)<\lab_x(T)\le\lab(T)$.

Now let $x\in E_I(T)$ and choose $H$ as above with $x=x_H$ and $\lab(H)\in I$. It follows that $\lab_x(T)$ lies in $I$ or its successor. Let $b$ be the upper endpoint of the cell of width $W$ containing $\lab_x(T)$. Then $a+W\le b\le a+2W$. At the lower endpoint $a$ we use the search for $H$, and at the upper endpoint $b$ the search for $T$. By~\eqref{eq:inherit} and~\eqref{eq:cell}, the left-hand side of~\eqref{eq:virtual} equals
\[
 d_T(x,a+W)-d_T(x,a)\le d_T(x,b)-d_H(x,a)<b-a\le 2W. \qedhere
\]
\end{proof}

\phantomsection\label{sec:peel}We next bound the depth of the rectangles whose labels lie in a short interval. Process the scales $W=N,N/2,\ldots,1$ in this order. Let $\F_W$ be the family present at the beginning of scale $W$, so $\F_N=\R$.

For $W>1$ and $H\in\F_W$, let $I$ be the cell of width $W$ containing $\lab(H)$. Remove $H$ if there is a point $P_H\in H$ such that among the members of $\F_W$ containing $P_H$ with labels in $I$, at least $10W$ meet the top side of $H$ and at least $10W$ meet its bottom side. The $2$ groups may overlap. Make all removals at scale $W$ simultaneously. For each removed $H$ fix such a point $P_H$ and denote its second coordinate by $y_H$.

At scale $1$ remove all the remaining rectangles without choosing points. Denote the scale at which $H$ is removed by $s(H)$. Since the scales are decreasing, $\F_W=\{H\in\R:s(H)\le W\}$.

Let $K=128$. For every interval $J$ of length at most $W$ we have
\begin{equation}\label{eq:depth}
                \dep\{H\in\F_W:\lab(H)\in J\}\le KW.
\end{equation}
For $W=N$ this follows from $D\le N$. Otherwise, suppose that more than $40W$ members of $\F_W$ through a point $P$ have labels in the same cell of width $2W$. Let $\mathcal U$ consist of the $20W$ of these rectangles with highest top sides and $\mathcal L$ of the $20W$ with lowest bottom sides. Since $|\mathcal U\cup\mathcal L|\le 40W$, we may choose a rectangle $H$ among the given rectangles outside this union. Every member of $\mathcal U$ meets the top side of $H$, and every member of $\mathcal L$ meets its bottom side, since all contain $P$. Thus $H$ would have been removed at scale $2W$. This contradiction proves~\eqref{eq:depth}, since $J$ meets at most $2$ cells of width $2W$ and $80W\le KW$.

Suppose that $H$ is removed at scale $W>1$ and crosses $T\in\F_W$ vertically. If $y_H\in Y_T$, then $T$ contains both endpoints of $X_H\times\{y_H\}$. For fixed $H$ we can therefore use~\eqref{eq:depth} to count such $T$ with labels close to $\lab(H)$. For the other pairs we reverse the roles of $H$ and $T$.

\begin{lemma}\label{lem:base}
Let $W>1$ and $T\in\F_W$. At most $4KW$ rectangles $H$ removed at scale $W$ cross $T$ vertically and satisfy
\[
             0<\lab(T)-\lab(H)\le W/2,\qquad y_H\notin Y_T.
\]
\end{lemma}

\begin{proof}
There are at most $2$ possible cells of width $W$ for $\lab(H)$. Fix a cell $I$ that occurs. Then $\lab(T)$ lies in $I$ or its successor. Let
\[
                         u=\min E_I(T),\qquad v=\max E_I(T).
\]
Recall that $E_I(T)$ is defined using all of $\R$. We claim that $X_H$ contains $u$ or $v$ for every $H$ counted in this cell.

Suppose otherwise. Since $x_H\in E_I(T)\cap X_H$, we have $X_H\subset(u,v)$. Write $P_H=(z,y_H)$, so $u<z<v$. If $y_H$ is below $Y_T$, choose $10W$ rectangles through $P_H$ meeting the top side of $H$ as in the removal rule. If $y_H$ is above $Y_T$, choose $10W$ such rectangles meeting the bottom side of $H$. In either case, each chosen rectangle $U$ satisfies $Y_U\supsetneq Y_T$ and $z\in X_U\cap X_T$. Thus $U\in\V(T)$ and $\lab(U)\in I$.

We show that at most $4$ points of $E_I(T)$ suffice to meet the horizontal projections of all $10W$ chosen rectangles. If $U$ does not cross $T$ vertically, then $X_U$ extends past an endpoint of $X_T$. Since $z\in X_U$ and $u,v\in X_T$, it follows that $u\in X_U$ or $v\in X_U$. If $U$ crosses $T$ vertically, then $X_U$ contains both $z$ and the witness $x_U\in E_I(T)$. Thus $X_U$ contains at least $1$ of the points
\[
                 \max\{x\in E_I(T):x\le z\},\qquad
                 \min\{x\in E_I(T):x\ge z\}.
\]
Both exist since $u<z<v$. By~\eqref{eq:virtual}, fewer than $2W$ of the chosen projections contain each of the $4$ points. This gives fewer than $8W$ projections, contradicting the choice of $10W$ rectangles.

This proves the claim. Fix $y\in Y_T$. Each $H$ counted in $I$ contains $(u,y)$ or $(v,y)$, so~\eqref{eq:depth} bounds their number by $2KW$. Summing over the at most $2$ cells proves the lemma.
\end{proof}

\phantomsection\label{sec:random}Let $\mathcal H$ consist of the rectangles removed at scale $W$ whose labels lie in a fixed interval of length $W/2$. We have shown that $\mathcal H$ has at most $5KW|\mathcal H|$ crossing pairs. Indeed, if $W=1$, all the labels are equal, so there are no crossings by Lemma~\ref{lem:adjacent}. For $W>1$, write each crossing pair as $H,T$ with $H$ crossing $T$ vertically. If $y_H\in Y_T$, fix $H$. There are at most $KW$ choices for $T$ by~\eqref{eq:depth}, since all such $T$ contain $(\min X_H,y_H)$. If $y_H\notin Y_T$, fix $T$. Lemma~\ref{lem:base} gives at most $4KW$ choices for $H$.

A rectangle $T$ may meet rectangles removed at many different scales. Bounding the expected number of such intersections separately by a constant at each scale would give only an $O(1+\log N)$ bound for $T$.

Instead, we distribute a unit of weight on $T$ among the scales at which it is present. We choose the sample so that if $T$ and $S$ are selected at scales $w<W$, then $w\le W/8$. For fixed $W\ge 8$ and $T\in\F_{W/8}$, we can thus sum over all possible smaller scales before estimating the contribution of the rectangles $S$ selected at scale $W$. We first describe the sampling and then use this estimate to determine the weights.

Either rectangle in a crossing may be sampled at the larger scale, so we use both directions. Let $+$ denote the vertical direction and $-$ the horizontal direction. We identify these signs with $+1$ and $-1$ in formulas. Let $J_+(R)=Y_R$ and $J_-(R)=X_R$. We say that $S$ \emph{spans} $T$ in direction $d$, and write $S\arr{d}T$, if
\[
            J_d(S)\supsetneq J_d(T)\qquad\text{and}\qquad
            J_{-d}(S)\cap J_{-d}(T)\ne\varnothing.
\]
This is a crossing in direction $d$ if also $J_{-d}(S)\subsetneq J_{-d}(T)$. We record $3$ observations.
\begin{enumerate}[label=(\roman*),ref=(\roman*),leftmargin=2.1em,itemsep=2pt,topsep=3pt]
\item\label{obs:side} If $S\arr{d}T$, then at least $1$ endpoint of $J_{-d}(S)$ belongs to $J_{-d}(T)$, since $S$ does not contain $T$. If the pair is not a crossing, then $J_{-d}(S)$ also contains an endpoint of $J_{-d}(T)$, so $S$ contains a side of $T$ parallel to direction $d$.
\item\label{obs:sign} If $S\arr{d}T$ is a crossing, then $d(\lab(T)-\lab(S))>0$. This follows from Lemma~\ref{lem:adjacent} applied to $S,T$ when $d=+$ and to $T,S$ when $d=-$.
\item\label{obs:corner} If $S$ and $T$ intersect and $T$ contains no corner of $S$, then $S\arr{d}T$ for some $d$. Indeed, on at least $1$ axis neither endpoint of the projection of $S$ lies in the projection of $T$, so the former interval strictly contains the latter.
\end{enumerate}

For each $S\in\R$, divide a unit of weight into nonnegative \emph{portions}. Each portion has a scale $W$ with $S\in\F_W$ and a sign $e\in\{+,-\}$. We distinguish the sign $e$, which specifies a side of the label $\lab(S)$ on the real line, from the direction $d$, which describes the relative positions of $2$ rectangles in the plane.

At scale $W$ we allow $2$ portions $q_W^+(S)$ and $q_W^-(S)$ with the indicated signs. At $W=s(S)$ we also allow a \emph{base portion} $p_W(S)$ of sign $+$. If $W>1$, this base portion carries the $2$ marks
\begin{equation}\label{eq:marks}
                        (\min X_S,y_S),\qquad(\max X_S,y_S).
\end{equation}
All other portions are unmarked. We use the same notation for a portion and its weight, and set missing weights equal to $0$. For each rectangle $T$ let
\[
       \rho_w(T)=\sum_{u\le w}\bigl(p_u(T)+q_u^+(T)+q_u^-(T)\bigr),
\]
where the sum is over the scales $u\le w$. In particular, $\rho_N(T)=1$.

Choose independently and uniformly a sign $e\in\{+,-\}$, a residue $j\in\{0,1,2\}$ and a point $t\in[-N/2,3N/2]$. Use the same choices for all rectangles. A portion on $S$ is eligible if its sign is $e$ and its scale $W$ satisfies
\begin{equation}\label{eq:random}
            \log_2 W\equiv j\pmod 3,\qquad W/4\le e(t-\lab(S))\le 3W/8.
\end{equation}
For fixed $S$ and $e$ the intervals of $t$ in~\eqref{eq:random} are disjoint for distinct scales. Indeed, the upper bound at scale $W/2$ is $3W/16<W/4$. Thus all eligible portions on $S$ have the same scale. Select at most $1$ eligible portion on $S$, giving each such portion of weight $a$ probability $a/W$ and selecting none with the remaining probability. This is possible since the weights sum to $1$ and $W\ge 1$. Conditional on $e,j,t$, make these choices independently for distinct rectangles.

Let $Z$ be the number of selected rectangles and $B$ the number of unordered intersecting pairs among them. For each portion the interval of $t$ in~\eqref{eq:random} has length $W/8$ and lies in $[-N/2,3N/2]$. The probability of selecting a portion of weight $a$ is therefore
\[
                 \frac16\cdot\frac{W/8}{2N}\cdot\frac aW=\frac{a}{96N}.
\]
In particular, each rectangle is selected with the same probability, and $\E Z=n/(96N)$.

Consider portions of weights $a,a'$ on distinct rectangles $S,T$ at scales $W\ge w$, respectively. For both to be selected, their signs and residues must agree. The corresponding intervals of $t$ overlap in length at most $w/8$. Thus the probability of selecting both portions is at most
\begin{equation}\label{eq:pair}
              \frac16\cdot\frac{w/8}{2N}\cdot\frac aW\cdot\frac{a'}w
                     =\frac{aa'}{96NW}.
\end{equation}
In particular, the upper bound in~\eqref{eq:pair} is independent of the smaller scale $w$.

When $W=w$, subtracting the inequalities in~\eqref{eq:random} for $S$ and $T$ gives $|\lab(T)-\lab(S)|\le W/8$ whenever both portions are eligible. When $W>w$, the restriction on the residues gives $w\le W/8$. In this case
\begin{equation}\label{eq:gap}
       W/8\le W/4-3w/8\le e(\lab(T)-\lab(S))\le 3W/8.
\end{equation}

To estimate $\E B$, consider intersecting rectangles $S,T$ sampled at scales $W\ge w$, respectively. If $T$ contains a corner of $S$ or a mark of the portion on $S$, we can fix that portion and use~\eqref{eq:depth} to count the choices for $T$. Otherwise $S$ spans $T$ in some direction $d$ by~\ref{obs:corner}. We will then fix $T$ and sum the weights of the possible portions on $S$.

For $T\in\F_W$ and a direction $d$, let $L_W^d(T)$ be the total weight of the portions of scale $W$ on rectangles $S$ for which
\begin{equation}\label{eq:load}
                 S\arr{d}T,\qquad 0<e(\lab(T)-\lab(S))\le W/2,
\end{equation}
Here $e$ is the sign of the portion. For $d=+$ omit any marked portion with $y_S\in Y_T$, since $T$ then contains a mark by~\ref{obs:side}. If $S\arr{d}T$ is a crossing, then~\ref{obs:sign} and~\eqref{eq:load} imply $e=d$. For other pairs we must allow both signs.

Let $b_W^d(T)$ be the sum over the same portions, with the same exception, restricted to
\begin{equation}\label{eq:band}
                    W/8\le e(\lab(T)-\lab(S))\le 3W/8.
\end{equation}
The narrower interval comes from~\eqref{eq:gap}. The wider interval in~\eqref{eq:load} allows us to replace $T$ by a rectangle with a nearby label in Lemma~\ref{lem:propagate}.

For pairs at the same scale, a bound of order $W$ on $L_W^d(T)$ cancels the factor $1/W$ in~\eqref{eq:pair}. For pairs at different scales, summing first over all portions on $T$ at scales $w\le W/8$ gives the factor $\rho_{W/8}(T)$. We choose $q_{W/8}^d(T)$ proportional to the resulting bound, so that we can then sum over $W$ using the unit weight on $T$.

\begin{lemma}\label{lem:samplepack}
Suppose that there are constants $M,\eta>0$ such that for every scale $W$ and direction $d$,
\begin{align}
              L_W^d(T)&\le MW &&(T\in\F_W),\label{eq:bounds}\\
           q_{W/8}^d(T)&=\frac{\eta}{W}\rho_{W/8}(T)b_W^d(T)
                         &&(W\ge 8,\ T\in\F_{W/8}).\label{eq:transfer}
\end{align}
Then
\[
                         \E B\le \frac{Cn}{96N},\qquad C=12K+M+\eta^{-1}.
\]
\end{lemma}

\begin{proof}
Consider portions of weights $a,a'$ on intersecting rectangles $S,T$ at scales $W\ge w$, respectively, that can be selected together. We sum~\eqref{eq:pair} over these pairs of portions.

First count the pairs for which $T$ contains a corner of $S$ or a mark of the portion on $S$. For $W=w$ we allow either ordering of the pair, and for $W>w$ we require that $S$ be the rectangle at the larger scale. In both cases $T\in\F_W$ and $|\lab(T)-\lab(S)|\le 3W/8$ by~\eqref{eq:random} and~\eqref{eq:gap}. Fix the portion on $S$. The possible labels of $T$ lie in an interval of length $3W/4$. Thus for each of the at most $6$ points under consideration, at most $KW$ choices for $T$ contain that point by~\eqref{eq:depth}. The portions on each $T$ have total weight at most $1$ over all admissible scales $w$. In each case the contribution for the fixed portion on $S$ is therefore at most
\[
                         \frac{a}{96NW}\,6KW=\frac{6Ka}{96N}.
\]
Summing over the portions on $S$ gives at most $6Kn/(96N)$ for each of the $2$ cases.

Consider the remaining pairs with $W=w$. Neither rectangle contains a corner of the other, so by~\ref{obs:corner} and~\ref{obs:side} the rectangles cross. Let $e$ be the common sign of their portions. Reversing the order of a crossing interchanges its direction, so we may assume that $S\arr{e}T$ is a crossing. By~\ref{obs:sign} and~\eqref{eq:random},
\[
                         0<e(\lab(T)-\lab(S))\le W/8.
\]
The portion on $S$ is counted in $L_W^e(T)$, since any omitted portion would have a mark in $T$. Fixing the portion on $T$ and using~\eqref{eq:pair} and~\eqref{eq:bounds}, we obtain a contribution of at most
\[
                    \frac{a'}{96NW}L_W^e(T)\le\frac{Ma'}{96N}.
\]
Summing over the portions on $T$ gives at most $Mn/(96N)$.

It remains to count the pairs with $W>w$ for which $T$ contains neither a corner of $S$ nor a mark of its selected portion. By~\ref{obs:corner} we have $S\arr{d}T$ for some $d$, even if $S$ contains a corner of $T$. The portion on $S$ is counted in $b_W^d(T)$ by~\eqref{eq:gap}, since the only portions omitted from this sum have a mark in $T$. Also $w\le W/8$, so $W\ge 8$ and $T\in\F_{W/8}$.

Fix $W$ and $T$. In summing~\eqref{eq:pair} we may include all portions on $T$ at scales at most $W/8$, regardless of their signs and residues, since all weights are nonnegative. Their total weight is $\rho_{W/8}(T)$. Thus the contribution for this $W$ and $T$ is at most
\begin{equation}\label{eq:absorb}
   \frac{\rho_{W/8}(T)}{96NW}\bigl(b_W^+(T)+b_W^-(T)\bigr)
      =\frac{q_{W/8}^+(T)+q_{W/8}^-(T)}{96\eta N},
\end{equation}
by~\eqref{eq:transfer}. For fixed $T$, distinct values of $W$ give distinct scales $W/8$. Hence the sum of the numerators on the right over all such $W$ is at most $1$. Summing~\eqref{eq:absorb} over $W$ and $T$ gives at most $n/(96\eta N)$. Adding the $4$ estimates proves the lemma.
\end{proof}

\phantomsection\label{sec:weight}We now construct portions satisfying~\eqref{eq:bounds} and~\eqref{eq:transfer}. Let
\[
                        M=32K,\qquad\eta=\frac{1}{256K}.
\]
Since $2\eta M=1/4$, the bound at scale $8w$ will ensure that the $2$ new portions at scale $w$ use at most $1/4$ of the available weight.

Process the scales in decreasing order. For $R\in\F_w$, let $\rho_w(R)$ be the weight still available on $R$ just before we process scale $w$. Thus
\[
             \rho_w(R)=1-\sum_{u>w}\bigl(p_u(R)+q_u^+(R)+q_u^-(R)\bigr).
\]
If $W=8w\le N$, let
\[
                   q_w^d(R)=\frac{\eta}{W}\rho_w(R)b_W^d(R)
                            \qquad(d=+,-).
\]
Both assignments use the same remainder $\rho_w(R)$. Since $R\in\F_W$, the sums $b_W^d(R)$ are already known. The new portion has sign $d$ even if some portions counted in $b_W^d(R)$ have sign $-d$. If $8w>N$, let $q_w^+(R)=q_w^-(R)=0$. At the removal scale $w=s(R)$ assign the remaining weight to the base portion
\[
                        p_w(R)=\rho_w(R)-q_w^+(R)-q_w^-(R).
\]
Otherwise let $p_w(R)=0$ and carry the remainder to the next scale.

The main point in proving~\eqref{eq:bounds} is to bound the sum of $q_w^d(R)$ over rectangles $R$ crossing $T$ in direction $d$ with labels close to $\lab(T)$. Each term depends on portions at scale $W=8w$ on rectangles $S$ spanning $R$ in direction $d$. We show that each such portion contributes to $L_W^d(T)$ and that, for fixed $S$ and $T$, we can pierce all the corresponding rectangles $R$ with $2$ points.

\begin{lemma}\label{lem:propagate}
Fix $W=8w\le N$, $T\in\F_w$ and a direction $d$. Let $\mathcal C$ consist of the $R\in\F_w$ for which $R\arr{d}T$ is a crossing and $0<d(\lab(T)-\lab(R))\le w/2$. For any nonnegative weights at scale~$W$,
\begin{equation}\label{eq:double}
                          \sum_{R\in\mathcal C} b_W^d(R)\le 2KwL_W^d(T).
\end{equation}
\end{lemma}

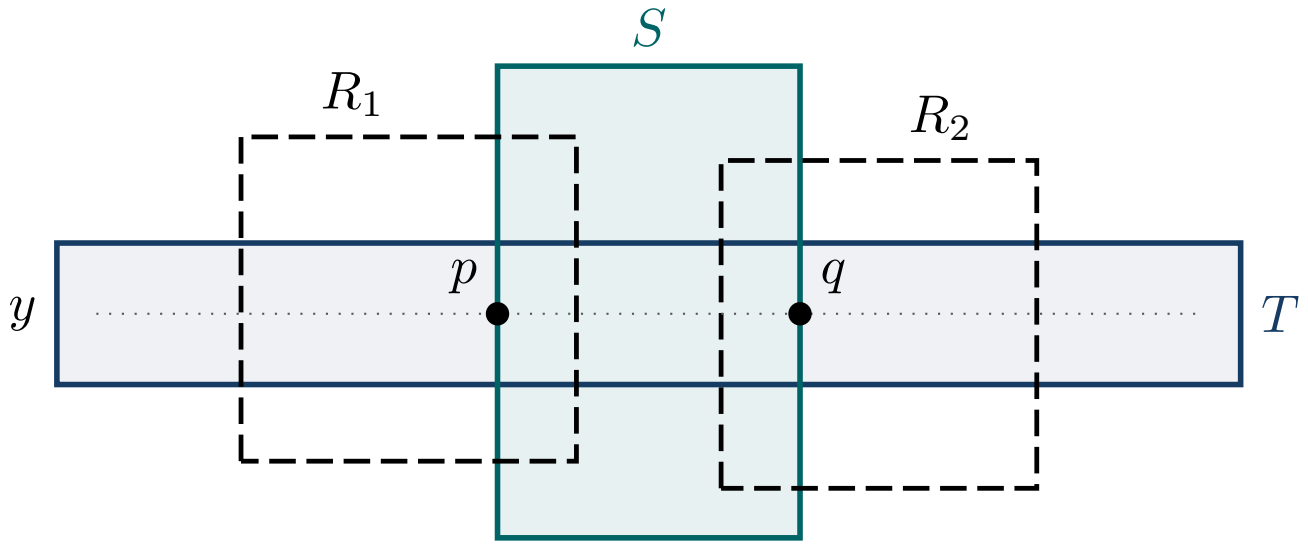
\begin{figure}[htbp]
\centering
\begin{tikzpicture}[x=.87cm,y=.78cm,font=\small]
 \fill[ink!7] (0,1.3) rectangle (9,2.5);
 \fill[teal!9] (3.35,0) rectangle (5.65,4);
 \draw[ink,line width=1.05pt] (0,1.3) rectangle (9,2.5);
 \draw[teal,line width=1.05pt] (3.35,0) rectangle (5.65,4);
 \draw[line width=.9pt,dash pattern=on 5pt off 2pt] (1.4,.65) rectangle (3.95,3.4);
 \draw[line width=.9pt,dash pattern=on 5pt off 2pt] (5.05,.42) rectangle (7.45,3.2);
 \draw[thin,black!65,dotted] (.3,1.9)--(8.7,1.9);
 \node[above,teal] at (4.5,4) {$S$};
 \node[right,ink] at (9,1.9) {$T$};
 \node[above] at (2.25,3.4) {$R_1$};
 \node[above] at (6.72,3.2) {$R_2$};
 \fill (3.35,1.9) circle (2.2pt) node[above left] {$p$};
 \fill (5.65,1.9) circle (2.2pt) node[above right] {$q$};
 \node[left] at (0,1.9) {$y$};
\end{tikzpicture}
\caption{The multiplicity bound for $d=+$. Fix $y\in Y_T$. Every $R$ crossing $T$ vertically with $S\arr{+}R$ contains $p=(\min X_S,y)$ or $q=(\max X_S,y)$. Here $p\in R_1\setminus R_2$ and $q\in R_2\setminus R_1$.}\label{fig:transfer}
\end{figure}

\begin{proof}
Fix a portion of sign $e$ on $S$ counted in $b_W^d(R)$ for some $R\in\mathcal C$. Since $S\arr{d}R$ and $R\arr{d}T$ is a crossing, we have
\[
 \begin{aligned}
 J_d(S)&\supsetneq J_d(R)\supsetneq J_d(T),\\
 J_{-d}(S)&\cap J_{-d}(R)\ne\varnothing,\qquad J_{-d}(R)\subsetneq J_{-d}(T).
 \end{aligned}
\]
Thus $S\arr{d}T$. If the portion is marked and $d=+$, then $y_S\notin Y_R$ and hence $y_S\notin Y_T$. Moreover, replacing $R$ by $T$ changes $e(\lab(R)-\lab(S))$ by at most $w/2=W/16$ in absolute value. By~\eqref{eq:band},
\[
             \frac{W}{16}=\frac W8-\frac w2
             \le e(\lab(T)-\lab(S))
             \le\frac{3W}8+\frac w2=\frac{7W}{16}.
\]
Thus~\eqref{eq:load} holds for the given sign $e$, whether or not $e=d$, and the portion is counted in $L_W^d(T)$.

To bound the multiplicity of this portion in~\eqref{eq:double}, fix a coordinate in $J_d(T)$ and combine it with each endpoint of $J_{-d}(S)$. The resulting $2$ points are independent of $R$. Consider any $R\in\mathcal C$ for which the portion is counted in $b_W^d(R)$. Its projection $J_d(R)$ contains the fixed coordinate. Since $S\arr{d}R$, observation~\ref{obs:side} gives an endpoint of $J_{-d}(S)$ in $J_{-d}(R)$. Thus these $2$ points pierce every such $R$. Figure~\ref{fig:transfer} illustrates the case $d=+$.

Since the labels in $\mathcal C$ lie in an interval of length $w/2$, at most $Kw$ members contain each point by~\eqref{eq:depth} at scale $w$. Each portion counted in $L_W^d(T)$ therefore occurs at most $2Kw$ times on the left of~\eqref{eq:double}, as desired.
\end{proof}

\begin{lemma}\label{lem:load}
The construction assigns nonnegative portions of total weight $1$ to each rectangle and satisfies~\eqref{eq:bounds} and~\eqref{eq:transfer}.
\end{lemma}

\begin{proof}
We proceed by induction in decreasing order of scale. Suppose that all portions assigned at scales larger than $w$ are nonnegative, that their total weight on each rectangle is at most $1$ and that~\eqref{eq:bounds} holds at those scales.

Let $R\in\F_w$. If $W=8w\le N$, then $b_W^d(R)\le L_W^d(R)\le MW$ for both directions, and hence
\[
          q_w^+(R)+q_w^-(R)\le 2\eta M\rho_w(R)=\tfrac14\rho_w(R).
\]
If $8w>N$, including at $w=N$, both portions vanish. Thus all assignments are nonnegative and use at most the available weight.

Fix $T\in\F_w$ and $d$. We bound the $3$ contributions to $L_w^d(T)$.

First, if $R\arr{d}T$ is not a crossing, then $R$ contains a side of $T$ parallel to direction $d$ by~\ref{obs:side}. Fix a point on each of these sides. The labels of all contributing rectangles lie in $[\lab(T)-w/2,\lab(T)+w/2]$, and the total weight on each rectangle is at most $1$. By~\eqref{eq:depth}, these portions contribute at most $2Kw$.

Now suppose that $R\arr{d}T$ is a crossing. By~\ref{obs:sign} and~\eqref{eq:load}, only portions of sign $d$ contribute. Since base portions have sign $+$, they contribute only for $d=+$. If $w=1$, no positive integer label difference is at most $w/2$. If $w>1$, each contributing base portion belongs to a rectangle $R$ removed at scale $w$ with $y_R\notin Y_T$. Lemma~\ref{lem:base} bounds the total contribution of these portions by $4Kw$.

Finally, the other portions on rectangles crossing $T$ are $q_w^d(R)$ with $R\in\mathcal C$ as in Lemma~\ref{lem:propagate}. These vanish if $8w>N$. Otherwise, using $\rho_w(R)\le 1$, Lemma~\ref{lem:propagate} and the induction hypothesis at $W=8w$, we obtain
\[
      \sum_{R\in\mathcal C}q_w^d(R)
      \le \frac{\eta}{W}\sum_{R\in\mathcal C}b_W^d(R)
      \le \frac{2Kw\eta}{W}L_W^d(T)
      \le 2K\eta Mw.
\]
Since $2\eta M=1/4$ and $M=32K$, adding the $3$ bounds gives $L_w^d(T)\le (6K+K/4)w\le Mw$. This completes the induction.

Assigning the remainder at $s(R)$ gives total weight $1$ on $R$. Hence $\rho_w(R)$ is the sum of its weights at scales at most $w$, and~\eqref{eq:transfer} holds by construction.
\end{proof}

\begin{proof}[Proof of Proposition~\ref{prop:depth} and Theorem~\ref{thm:packing}]
By Lemmas~\ref{lem:samplepack} and~\ref{lem:load},
\[
                \E Z=\frac{n}{96N},\qquad \E B\le C\E Z,
                \qquad C=12K+M+\eta^{-1}=38\,400.
\]
Keep each selected rectangle independently with probability $\delta=1/(2C)$. From each surviving intersecting pair choose a member for deletion and delete all chosen rectangles. Each pair survives with probability $\delta^2$, so the expected size of the resulting matching is at least
\[
       \delta\E Z-\delta^2\E B
       \ge \delta(1-\delta C)\E Z
       =\frac{n}{384CN}\ge\frac{n}{768CD},
\]
where the last inequality follows from $N<2D$. Some matching therefore has at least $n/(768CD)$ members. This proves Proposition~\ref{prop:depth} with $A=768C=29\,491\,200$. Theorem~\ref{thm:packing} follows from Lemma~\ref{lem:lp}.
\end{proof}

For Corollary~\ref{cor:ramsey}, suppose that $\F$ is nonempty, no $t$ members have a common point and $\nu(\F)\le s-1$. Theorem~\ref{thm:packing} gives $|\F|\le A(t-1)(s-1)$, as desired. In terms of the intersection graph $G$ of $\F$, Theorem~\ref{thm:packing} states that
\[
                       |V(G)|\le A\alpha(G)\omega(G),
\]
since $\nu(\F)=\alpha(G)$ and the depth of $\F$ is $\omega(G)$. In particular, every family of $n$ rectangles contains $\Omega(\sqrt n)$ members that are pairwise disjoint or have a common point.

The fractional matching number $\nu^*(\F)$ is the optimum of the standard clique relaxation for the unweighted maximum independent set problem for rectangles. Thus the bound $\nu^*(\F)\le A\nu(\F)$ gives an integrality gap of at most $A$ for this relaxation. For the connection with Ramsey bounds, see Chalermsook and Walczak~\cite{cw}. After the first version of this paper appeared, Gajjala, Raman and Ray~\cite{grr} extended the argument of Proposition~\ref{prop:depth} to arbitrary nonnegative weights and obtained an integrality gap of at most $2^{18}$.

\section{Proof of Theorem~\ref{thm:main}}\label{sec:round}

By Proposition~\ref{prop:depth} and Lemma~\ref{lem:lp}, every subfamily $\mathcal G\subseteq\F$ satisfies $\tau^*(\mathcal G)\le A\nu(\mathcal G)$. A result of Rao, Eom and Kim~\cite{rek} now gives $\tau(\F)=O(\nu(\F))$. We include a self-contained proof using pairs of auxiliary points in place of the quadruples in their argument.

Let $k=\nu(\F)$. It suffices to find $O(k)$ points such that the rectangles they miss have matching number at most $\lfloor k/2\rfloor$, since we can then repeat the argument on the remaining family. We draw these points from a normalized fractional piercing. We then draw $s$ auxiliary pairs of points independently and ask how likely it is that their boxes are disjoint, have large measure and avoid the first sample. If the first sample misses a matching of size $s$, the $s!$ assignments of the pairs to the members of the matching give a lower bound on this probability. For the upper bound, we count the pairings that give disjoint boxes and estimate the probability that the first sample misses their union.

In this section $e$ denotes the base of the natural logarithm. For points $u,v$ in the plane, let $[u,v]_{\rm box}$ denote the smallest closed axis-parallel rectangle containing $u$ and $v$.

\begin{lemma}\label{lem:sample}
Let $\F$ be a family of rectangles and let $\mu$ be a finitely supported probability measure in the plane such that $\mu(R)\ge 1/r$ for every $R\in\F$, where $r\ge 1$. Draw $m$ points independently with law $\mu$. For every integer $s\ge 1$, the probability that the missed rectangles contain $s$ pairwise disjoint members is at most
\[
             \left[1080\left(\frac{er}{2s}\right)^2
                            \exp\left(-\frac{m}{60r}\right)\right]^s.
\]
\end{lemma}

\begin{proof}
Let $P$ be the sample of $m$ points and let $\mathcal E$ be the event that $P$ misses $s$ pairwise disjoint members of $\F$. Independently of $P$, draw $2s$ independent auxiliary points with law $\mu$ and group consecutive draws into $s$ pairs. Given $P$, let $Q(P)$ be the conditional probability that the boxes of these pairs are pairwise disjoint, each has $\mu$-mass at least $1/(60r)$ and all avoid $P$.

Suppose that $P$ misses a matching of size $s$. To bound $Q(P)$ from below, we will assign the auxiliary pairs to the members of this matching. We first show that if $U,V$ are independent points drawn from a finitely supported probability measure $\lambda$ in the plane, then
\begin{equation}\label{eq:pairmass}
                  \pr\bigl(\lambda([U,V]_{\rm box})\ge 1/60\bigr)\ge 1/60.
\end{equation}
Order $5$ independent draws from $\lambda$ by their first coordinates, breaking ties arbitrarily. Their second coordinates contain a monotone subsequence of length $3$. Indeed, record at each position the lengths of the longest nondecreasing and strictly decreasing subsequences ending there. For any $2$ positions, the later one extends a nondecreasing subsequence ending at the earlier position if its second coordinate is at least as large, and a strictly decreasing subsequence otherwise. Thus the $5$ pairs are distinct, and they cannot all belong to $\{1,2\}^2$.

The middle point of the triple lies in the box determined by the other $2$. Among the original draw labels there are $5\binom42=30$ choices of a distinguished point and an unordered pair of other points. For each choice, the probability that the distinguished point lies in the box of the pair is $\E\lambda([U,V]_{\rm box})$. Since at least $1$ of these events always occurs, the union bound gives
\[
      \frac1{30}\le \E\lambda([U,V]_{\rm box})
      \le \frac1{60}+\pr\bigl(\lambda([U,V]_{\rm box})\ge 1/60\bigr),
\]
proving~\eqref{eq:pairmass}.

On $\mathcal E$, fix a matching of size $s$ missed by $P$ and assign the $s$ auxiliary pairs bijectively to its members. The probability that both points of a pair lie in its assigned rectangle $R$ is $\mu(R)^2\ge 1/r^2$. Conditional on this event, the points are independent with law $\lambda=\mu(\,\cdot\mid R)$. Their box lies in $R$ and, by~\eqref{eq:pairmass}, has $\mu$-mass at least $\mu(R)/60\ge 1/(60r)$ with probability at least $1/60$. These boxes lie in disjoint rectangles missed by $P$. The pairs are independent, and the events corresponding to the $s!$ assignments are mutually exclusive since the rectangles are disjoint. Thus
\[
                         Q(P)\ge \frac{s!}{(60r^2)^s}
                         \qquad\text{on }\mathcal E.
\]

To bound $\E Q(P)$ from above, we count the ways to pair the auxiliary points. We claim that any $2s$ labeled points admit at most $3^{2s}$ pairings with pairwise disjoint boxes. Order the points by their first coordinates, breaking ties by their labels. Call the earlier point of each pair its start and the later point its end. Use $3$ symbols to distinguish a start, an end whose start is at or below it, and an end whose start is above it.

These symbols determine the pairing. Indeed, when we reach an end, its mate must be the nearest still unpaired start in the indicated vertical direction. Otherwise some other unpaired start has second coordinate between those of the mates, including the endpoints. Since that start is still unpaired, the first coordinate of its mate is at least the current first coordinate. Hence the $2$ boxes intersect at the point with the current first coordinate and the second coordinate of the other start. The same argument rules out a tie for the nearest start. We can therefore recover each pair in turn, proving the claim.

By exchangeability we may permute the $2s$ auxiliary draws uniformly before forming the pairs. For any fixed labeled draws, at most $3^{2s}2^s s!$ permutations yield disjoint boxes, since the $s$ pairs can be ordered in $s!$ ways and the points of each pair in $2$ ways. If the boxes are disjoint and each has mass at least $1/(60r)$, their union has mass at least $s/(60r)$. The probability that $P$ misses this union is at most $\exp(-ms/(60r))$, by independence. Thus
\[
                   \E Q(P)\le \frac{3^{2s}2^s s!}{(2s)!}
                          \exp\left(-\frac{ms}{60r}\right).
\]
Combining the $2$ bounds gives
\[
              \pr(\mathcal E)\le\frac{(60r^2)^s}{s!}\E Q(P)
              \le \frac{(1080r^2)^s}{(2s)!}\exp\left(-\frac{ms}{60r}\right).
\]
The result follows from $(2s)!\ge(2s/e)^{2s}$.
\end{proof}

\begin{proof}[Proof of Theorem~\ref{thm:main}]
Let $k=\nu(\F)$. If $k=0$, then $\F$ is empty. Otherwise, let $r=\tau^*(\F)$. Then $1\le r\le Ak$ by Lemma~\ref{lem:lp}. Dividing the weights of an optimal fractional piercing by $r$ gives a probability measure $\mu$ with $\mu(R)\ge 1/r$ for every $R\in\F$. Apply Lemma~\ref{lem:sample} with
\[
                 s=\lfloor k/2\rfloor+1,\qquad
                 m=\left\lceil 60Ak\log(2160e^2 A^2)\right\rceil,
\]
where $\log$ denotes the natural logarithm. Since $2s>k$ and $r\le Ak$, we have
\[
           1080\left(\frac{er}{2s}\right)^2\exp\left(-\frac{m}{60r}\right)
           \le \frac{1080e^2A^2}{2160e^2A^2}=\frac12.
\]
Thus the probability that the sample misses a matching of size $s$ is at most $2^{-s}<1$. Hence for some set of at most $m$ points the unpierced rectangles have matching number at most $s-1=\lfloor k/2\rfloor$.

Repeat the argument on the unpierced family, choosing a new optimal fractional piercing at each step. The successive positive matching numbers sum to at most $k+k/2+k/4+\cdots=2k$. When the matching number is $k_i\ge 1$, the ceiling adds at most $1\le k_i$ to the number of points. Thus the total number of points is at most $ck$, where
\[
                c=2\bigl(1+60A\log(2160e^2 A^2)\bigr)<1.6\cdot 10^{11}. \qedhere
\]
\end{proof}

\medskip\noindent\textbf{Acknowledgment.}\enspace OpenAI's ChatGPT was used to develop the proofs and prepare the manuscript. Theorems~\ref{thm:main} and~\ref{thm:packing} have been formally verified in Lean~4.

\end{document}